\documentclass[12pt,a4paper]{amsart}

\usepackage{amsmath,amssymb,amsthm,mathtools}
\usepackage{mathrsfs}
\usepackage[colorlinks=true,linkcolor=blue,citecolor=blue]{hyperref}
\usepackage[msc-links,backrefs]{amsrefs}

\numberwithin{equation}{section}

\theoremstyle{definition}
\newtheorem{thm}{Theorem}[section]
\newtheorem{lem}[thm]{Lemma}
\newtheorem{pro}[thm]{Proposition}
\newtheorem{cor}[thm]{Corollary}
\newtheorem{eg}[thm]{Example}

\theoremstyle{remark}
\newtheorem{rem}[thm]{Remark}

\newcommand{\Q}{\mathbb{Q}}
\newcommand{\Z}{\mathbb{Z}}
\newcommand{\scrP}{\mathscr{P}}
\newcommand{\Ab}{\mathrm{ab}}
\newcommand{\ab}{\mathrm{ab}}
\newcommand{\Ker}{\operatorname{Ker}}
\newcommand{\LR}{\Longleftrightarrow}
\newcommand{\xr}{\langle X\mid R\rangle}


\begin{document}
\title[Quotients of braid groups]{Second homology of quotients of \\ braid groups and groups admitting Wirtinger presentations}
\author{Toshiyuki Akita}
\address{Department of Mathematics, Faculty of Science, Hokkaido University,
Sapporo, 060-0810 Japan}
\email{akita@math.sci.hokudai.ac.jp}

\begin{abstract} 
Let $B_n(r)$ be the quotient of the braid group $B_n$ obtained by adding the relations $\sigma_i^r=1$ for the standard generators. We determine the second integral homology $H_2(B_n(r))$. More generally, we study analogous quotients of groups defined by finite Wirtinger presentations. Applications to Artin groups and groups defined by word labelled oriented graphs are also given. 
\end{abstract}

\maketitle

\section{Introduction}

Let $B_n$ $(n\geq 3)$ be the braid group on $n$ strands.
The group $B_{n}$ has a finite presentation with generators $\sigma_i$ $(1 \le i \le n-1)$
and relations (the braid relations)
\begin{equation}\label{eq:braid-relation}
\sigma_i \sigma_j \sigma_i = \sigma_j \sigma_i \sigma_j \quad (|i-j|=1),\quad
\sigma_i \sigma_j = \sigma_j \sigma_i \quad (|i-j|\ge 2).
\end{equation}
For each integer $r \ge 2$, let $B_n(r)$ denote the quotient group obtained from $B_n$ by adding the relations
\[\sigma_i^r = 1\quad (1 \le i \le n-1).\]
Since all the generators $\sigma_{i}$ are mutually conjugate, it is enough to add only one relation $\sigma_1^r = 1$.
The group $B_n(2)$ is isomorphic to the symmetric group $\mathfrak{S}_n$ on $n$ letters.
Coxeter \cite{coxeter} proved a necessary and sufficient condition for $B_n(r)$ to be finite.
More precisely, $B_n(r)$ is finite if and only if $r=2$ or
\[(n,r)=(3, 3), (3, 4), (4, 3), (3, 5), (5, 3).\]
Moreover, Coxeter found a one-to-one correspondence between the finite groups
$B_n(r)$ with $r\geq 3$ and the regular polyhedra.
More precisely, suppose that a regular polyhedron has Schl\"afli symbol $\{n,r\}$. 
That is, each face is a regular $n$-gon and $r$ faces meet at each
vertex. If the polyhedron has $f$ faces, then the order of the corresponding
finite group is given by
\[
|B_n(r)|=\left(\frac{f}{2}\right)^{n-1}n!.
\]
Assion \cite{MR0511837} gave another proof of the necessary and sufficient condition for $B_n(r)$ to be finite by using the Burau representation of the braid group.
The finite groups $B_n(r)$ are discussed in detail in Murasugi--Kurpita \cite{MR1731872}*{Chapter~5}.
Recently, similar quotient groups have also appeared in studies of knot groups and LOT groups \cite{gerecke-harlander-manheimer-oakley-rahman}, surface braid groups \cite{MR5032189}, congruence subgroups \cite{bellingeri-damiani-ocampo-stylianakis}, and $n$-enveloping groups of $n$-quandles \cites{MR4682853,MR4971893}.
Previous studies have mainly concerned the finiteness and group structure of
$B_n(r)$ and similar quotient groups, while their homology appears not to have
been studied.
It follows immediately from the presentation of $B_n(r)$ that
\[
H_{1}(B_{n}(r))\cong B_{n}(r)/[B_{n}(r),B_{n}(r)]\cong\Z/r.
\]
In this paper, we determine the second integral homology group of $B_n(r)$ as follows.
\begin{thm}\label{thm:main}
If $n=3$, then $H_{2}(B_{n}(r))=0$ for every $r\geq 2$. If $n\geq 4$, then
\[
H_{2}(B_{n}(r))\cong\begin{cases}
\Z/2 & \text{if $r$ is even}, \\
0 & \text{if $r$ is odd}.
\end{cases}
\]
Therefore, $H_{1}(B_{n}(r);\Q)=H_{2}(B_{n}(r);\Q)=0$ for every $n\geq 3$ and $r\geq 2$.
\end{thm}

Theorem~\ref{thm:main} follows from well-known facts about the second homology
of braid groups and symmetric groups, together with the following theorem.
\begin{thm}[Theorems~\ref{thm:surj-Wirtinger} and~\ref{thm:exponent}]\label{thm:braid-surj-ann}\
\begin{enumerate}
\item[(1)] The homomorphism $H_2(B_n)\to H_2(B_n(r))$ induced by the canonical surjection $B_n\to B_n(r)$ is surjective.
\item[(2)] Every element of $H_2(B_n(r))$ is annihilated by $r$.
Equivalently, $rH_2(B_n(r))=0$.
\end{enumerate}
\end{thm}
We prove a more general version of Theorem~\ref{thm:braid-surj-ann} for the canonical quotient map
$G\to G(r)$, where $G$ is defined by a finite Wirtinger presentation.
We briefly describe the organization of the remainder of the paper.
In \S\ref{sec:Wirtinger}, we introduce a group $G$ defined by a finite Wirtinger presentation and its quotient group $G(r)$.
In \S\ref{sec:Stallings}, we use the Stallings exact sequence to prove Theorem~\ref{thm:surj-Wirtinger}, which generalizes Theorem~\ref{thm:braid-surj-ann}~(1).
In \S\ref{sec:Pontryagin}, we use Pontryagin products to prove Theorem~\ref{thm:exponent}, which generalizes Theorem~\ref{thm:braid-surj-ann}~(2).
In \S\ref{sec:proof-main-thm}, we prove Theorem~\ref{thm:main} by using Theorems~\ref{thm:surj-Wirtinger} and~\ref{thm:exponent}.
In \S\ref{sec:Artin}, we apply these results to the second homology of the quotient group $A(r)$ of an Artin group $A$.
Finally, in \S\ref{sec:WLOG}, we use word labelled oriented graphs (WLOGs) to give a sufficient condition for the second homology groups of a group $G$ defined by a finite Wirtinger presentation and its quotient group $G(r)$ to vanish, and apply it to knot groups.

\subsection*{Notation}
Let $G$ be a group and let $N$ be a normal subgroup of $G$.
For $g,h\in G$ satisfying $gN=hN\in G/N$, we write
\[
g \equiv h \bmod N.
\]
We write the left coset $gN$ as $g\bmod N$.
We denote the cyclic group of order $n$ by $\Z/n$, and the abelianization of a group $G$ by $G_{\mathrm{ab}}$.
For $g,h\in G$ and any integer $m\geq 1$, we define
\[
(gh)_m\coloneqq \underbrace{ghgh\cdots}_{m\text{ letters}}
\in G.
\]
For example,
\[
(gh)_1=g,\ (gh)_2=gh,\ (gh)_3=ghg,\ (gh)_4=ghgh,
\]
and so on.
Unless otherwise specified, homology groups are taken with coefficients in $\Z$.

\section{Wirtinger presentations}\label{sec:Wirtinger}
A presentation $\mathscr{P}=\langle X\mid R\rangle$ of a group is called a Wirtinger presentation
if every relation is a conjugacy relation of the form
\[
w^{-1}xw=y\quad (x,y\in X, w\in F(X)),
\]
where $F(X)$ is the free group on $X$.
The name ``Wirtinger presentation'' comes from the Wirtinger presentation of a knot group.
A Wirtinger presentation $\scrP=\xr$ is called finite if it is a finite presentation.
For simplicity, we consider finite Wirtinger presentations in this paper.
The finite presentation \eqref{eq:braid-relation} of the braid group can be rewritten as a finite Wirtinger presentation with generators $\sigma_i$ $(1\leq i\leq n-1)$.
Indeed, the relations \eqref{eq:braid-relation} can be rewritten as conjugacy relations as follows:
%\[
\begin{gather*}
\sigma_i \sigma_j \sigma_i = \sigma_j \sigma_i \sigma_j \Longleftrightarrow 
(\sigma_j \sigma_i)^{-1} \sigma_i (\sigma_j \sigma_i)=\sigma_j, \\
\sigma_i\sigma_j=\sigma_j\sigma_i\LR\sigma_j^{-1} \sigma_i \sigma_j = \sigma_i.
\end{gather*}
%\]
Groups admitting Wirtinger presentations have been studied under various names, including Wirtinger groups \cite{Yajima}, C-groups \cite{Kulikov}, orientable C-groups \cite{MR1392843}, LOG groups \cite{Howie}, and WLOG groups \cite{MR3349953}.
Let $G$ be the group defined by a finite Wirtinger presentation $\scrP=\xr$, and let $\mathscr{C}\subseteq X$ be a set of representatives of the conjugacy classes of $X$ in $G$.
The following proposition follows easily from the presentation.
\begin{pro}\label{pro:Wirtinger-H_1}
The first homology group $H_1(G)\cong G_\ab$ is a finitely generated free abelian group with basis $x\bmod [G,G]$ $(x\in\mathscr{C})$. Namely, $H_1(G)\cong\Z^{\oplus\mathscr{C}}$.
\end{pro}
Let $G$ be the group defined by a finite Wirtinger presentation $\scrP=\langle X\mid R\rangle$, and let $r\geq 2$ be an integer.
We denote by $G(r)$ the group obtained by adding the relations $x^r=1$ $(x\in X)$.
Namely, $G(r)$ is the group defined by the finite presentation
\[
\mathscr{P}(r)\coloneqq \langle X\mid R\cup\{x^r=1\mid x\in X\}\rangle.
\]
The same group $G(r)$ is obtained by adding only the relations $x^r=1$ $(x\in\mathscr{C})$ to $\scrP$.
Note that $G(r)$ depends on the presentation $\scrP$ of $G$, and not only on the group $G$.
The following proposition follows easily from the presentation of $G(r)$.
\begin{pro}\label{pro:Wirtinger--quotient-H_1}
The first homology group $H_1(G(r))\cong G(r)_\ab$ is a finitely generated free $\Z/r$-module with basis $x\bmod [G(r),G(r)]$ $(x\in\mathscr{C})$. Namely, $H_1(G(r))\cong (\Z/r)^{\oplus\mathscr{C}}$.
\end{pro}
\begin{rem}
A set $\mathscr{C}$ of representatives of the conjugacy classes of $X$ in $G$ is also a set of representatives of the conjugacy classes of $X$ in $G(r)$.
\end{rem}

\section{The Stallings exact sequence}\label{sec:Stallings}
To apply the Stallings exact sequence associated with a group extension $1\to N\xrightarrow{i} G\xrightarrow{\pi} Q\to 1$ (Stallings \cite{MR0175956})
\[
H_2(G)\xrightarrow{\pi_*} H_2(Q)\xrightarrow{\delta} N/[G,N]
\xrightarrow{i_*} G_\Ab \xrightarrow{\pi_*} Q_\Ab \to 0,
\]
we first prove the following lemma.
A proof of the Stallings exact sequence can also be found in Hilton--Stammbach \cite{hilton}*{Chapter VI, Corollary 8.2}.
\begin{lem}\label{lem:Hopf-type}
Let $ G $ be a group and $ N $ a normal subgroup of $ G $.  
Suppose that $ N $ is the normal closure in $G$ of finitely many elements  
$ n_1, n_2, \dots, n_k \in N $.
Then every element of the abelian group $ N/[G, N] $ is represented by an element of the form
\[
\prod_{i=1}^k n_i^{\ell(i)} \bmod [G, N] \quad (\ell(i)\in\Z).
\]
\end{lem}
\begin{proof}
The quotient $N / [G, N]$ is an abelian group since $[N,N]\subset [G,N]$.
Let $g \in G$ and $n \in N$.
Since $[g,n]=gng^{-1}n^{-1}\in [G,N]$, we have
\[
g n g^{-1} \equiv n \bmod [G, N].
\]
This implies that 
any element of $ N / [G, N] $ is represented by a product of powers of the 
normal generators $ n_i$:
\[
\prod_{i=1}^{k} n_i^{\ell(i)} \in N.
\qedhere\]
\end{proof}

\begin{pro}\label{pro:surjectivity-general}
Consider a group extension
$
1 \to N \xrightarrow{i} G \xrightarrow{\pi} Q
  \to 1.
$
Suppose that $N$ is the normal closure in $G$ of finitely many elements
$
n_1,n_2,\dots,n_k \in N.
$
Consider the homomorphism induced by the inclusion $i\colon N\to G$:
\[
i_*\colon N/[G,N]\longrightarrow G_{\mathrm{ab}},
\quad
n \bmod [G,N]\longmapsto n \bmod [G,G].
\]
If
$
i_*(n_1),i_*(n_2),\dots,i_*(n_k)
  \in G_{\mathrm{ab}}
$
are linearly independent in $G_\ab$, then $N/[G,N]$ is a free abelian group with basis $n_i\bmod [G,N]$ $(1\leq i\leq k)$, and the homomorphism induced by $\pi$
\[
\pi_*\colon H_2(G)\longrightarrow H_2(Q)
\]
is surjective.
\end{pro}
\begin{proof}
Since $N$ is the normal closure in $G$ of $n_1,n_2,\dots,n_k$, Lemma~\ref{lem:Hopf-type} implies that $N/[G,N]$ is generated by $n_i\bmod [G,N]$ $(1\leq i\leq k)$.
On the other hand, since their images $i_*(n_1),i_*(n_2),\dots,i_*(n_k)$ are linearly independent in $G_{\mathrm{ab}}$, the elements $n_i\bmod [G,N]$ $(1\leq i\leq k)$ are also linearly independent.
Therefore, $N/[G,N]$ is a free abelian group with these elements as a basis.
Moreover, since the images of this basis are linearly independent,
\[ i_*\colon N/[G,N]\to G_{\mathrm{ab}} \]
is injective.
Next, consider the Stallings exact sequence associated with the extension $1 \to N \xrightarrow{i} G \xrightarrow{\pi} Q  \to 1$:
\[
H_2(G)\xrightarrow{\pi_*} H_2(Q)\xrightarrow{\delta} N/[G,N]
\xrightarrow{i_*} G_\Ab \xrightarrow{\pi_*} Q_\Ab \to 0.
\]
In this sequence, $\pi_*\colon H_2(G)\to H_2(Q)$ is surjective if and only if $\delta$ is the zero map, 
if and only if $i_*$ is injective.
Since $i_*$ is injective by the above argument, this completes the proof.
\end{proof}

\begin{thm}\label{thm:surj-Wirtinger}
Let $G$ be the group defined by a finite Wirtinger presentation $\scrP=\xr$, and let $r\geq 2$ be an integer.
The homomorphism $\pi_*\colon H_2(G)\to H_2(G(r))$ induced by the canonical projection $\pi\colon G\to G(r)$ is surjective.
\end{thm}
\begin{proof}
Let $\mathscr{C}$ be a set of representatives of the conjugacy classes of $X$ in $G$.
Then $\mathscr{C}$ is finite, and
$N\coloneqq\Ker(\pi\colon G\to G(r))$
is the normal closure in $G$ of $\{x^r\mid x\in\mathscr{C}\}$.
On the other hand, by Proposition~\ref{pro:Wirtinger-H_1},
$G_\ab$ is a free abelian group with basis $x\bmod [G,G]$ $(x\in\mathscr{C})$.
Therefore, $\{x^r\bmod [G,G]\mid x\in\mathscr{C}\}$ is linearly independent in $G_\ab$.
Hence, Proposition~\ref{pro:surjectivity-general} implies that $\pi_*$ is surjective.
\end{proof}

\begin{cor}\label{cor:vanishing}
Let $G$ be the group defined by a finite Wirtinger presentation $\scrP=\xr$.
If $H_2(G)=0$, then $H_2(G(r))=0$ for every $r\geq 2$.
\end{cor}

\begin{rem}
Let $A$ be an Artin group and let $W$ be the Coxeter group corresponding to $A$ (cf.~\S\ref{sec:Artin}).
The author and Liu proved, by using Hopf's theorem, that the homomorphism
$\pi_*\colon H_2(A)\to H_2(W)$ induced by the canonical surjection $\pi\colon A\to W$ is surjective
(Akita--Liu \cite{MR3748252}*{Theorem~3.20}).
Theorem~\ref{thm:surj-Wirtinger} is a significant generalization of this result.
\end{rem}

\section{Pontryagin products}\label{sec:Pontryagin}
Let $G$ be a group and let $g,h\in G$ be commuting elements, that is, $[g,h]=1$.
Then
\[
g\wedge h\coloneqq [g|h]-[h|g]\in H_{2}(G)
\]
is called the Pontryagin product of $g$ and $h$, 
where the right-hand side denotes the homology class represented by the corresponding cycle in the normalized bar complex.
Let $G=F/R$, where $F$ is a free group and $R$ is a normal subgroup of $F$, and let $s\colon G\to F$ be a set-theoretic section.
Under the isomorphism $H_{2}(G)\cong R\cap [F,F]/[F,R]$ in Hopf's theorem, we have
\[
H_{2}(G)\ni g\wedge h \longmapsto [s(g),s(h)]\bmod [F,R]\in \frac{R\cap [F,F]}{[F,R]}
\]
(cf. Akita \cite{akita-even-Artin}*{Proposition 6.2}).
The following properties of Pontryagin products are stated without proof in Edmonds--Livingston \cite{MR0769296}.

\begin{pro}[Edmonds--Livingston \cite{MR0769296}*{Proposition 2.3}]\label{pro:properties-Pont}
Let $G$ be a group. Pontryagin products satisfy the following properties.
\begin{enumerate}
\item[(1)] $g\wedge g=g\wedge 1=1\wedge g=0$.
\item[(2)] If $[g,h]=1$, then $g\wedge h=-h\wedge g$.
\item[(3)] If $[g,h]=[g,k]=1$, then $g\wedge (hk)=g\wedge h+g\wedge k$.
%,\quad $(hk)\wedge g=h\wedge g+k\wedge g$.
\label{eq:boundary}
\item[(4)] If $[g,h]=1$, then $(kgk^{-1})\wedge (khk^{-1})=g\wedge h$ for every $k\in G$.
\end{enumerate}
\end{pro}
Only (3) is nontrivial, and its proof can be found in Akita \cite{akita-even-Artin}*{Proposition 6.1}.
The following theorem of Kuz\cprime min~\cite{MR1392843} is fundamental to the study of the low-dimensional homology of groups admitting Wirtinger presentations.
\begin{thm}[Kuz\cprime min \cite{MR1392843}*{Theorem 1}]\label{thm:Kuzmin}
Let $G$ be the group defined by a Wirtinger presentation $\scrP=\xr$, where $\scrP$ is not necessarily finite.
Then $H_2(G)$ is generated by elements of the form $x\wedge g$ $(x\in X, g\in G, [x,g]=1)$.
\end{thm}
Kuz\cprime min \cite{MR1392843}*{Theorem 1} gives a necessary and sufficient condition for a group $G$ to admit a possibly infinite Wirtinger presentation, and Theorem~\ref{thm:Kuzmin} is a consequence of this result.

\begin{thm}\label{thm:exponent}
Let $G$ be the group defined by a finite Wirtinger presentation
$\mathscr{P}=\langle X\mid R\rangle$, and let $r\geq 2$ be an integer.
Every element of $H_2(G(r))$ is annihilated by $r$.
Equivalently,
\[
rH_2(G(r))=0.
\]
\end{thm}
\begin{proof}
As before, let $\pi\colon G\to G(r)$ be the canonical surjection, and let $\pi_*\colon H_2(G)\to H_2(G(r))$ be the induced homomorphism.
By Theorem~\ref{thm:surj-Wirtinger}, $\pi_*$ is surjective.
Therefore, for every $u\in H_2(G(r))$, there exists $v\in H_2(G)$ such that $u=\pi_*(v)$.
By Theorem~\ref{thm:Kuzmin}, we may write
\[ 
v= \sum_i n_i(x_i\wedge g_i) \in H_2(G) \quad 
(n_i\in\mathbb{Z},\, x_i\in X,\, g_i\in G,\, [x_i,g_i]=1).
\] 
Since Pontryagin products are natural with respect to group homomorphisms, we have
\[
u=\pi_*(\sum_i n_i(x_i\wedge g_i))=\sum_i n_i(\pi(x_i)\wedge \pi(g_i)).
\]
By the definition of $G(r)$, we have $\pi(x)^r=1$.
Therefore, Proposition~\ref{pro:properties-Pont} implies that
\[
ru=r\sum_i n_i(\pi(x_i)\wedge \pi(g_i))=0
\]
because
\[
r(\pi(x_i)\wedge \pi(g_i))=\pi(x_i)^r\wedge \pi(g_i)=1\wedge \pi(g_i)=0.
\qedhere\]
%\[
%ru=r\sum_i n_i(\pi(x_i)\wedge \pi(g_i))=\sum_i n_i(\pi(x_i)^r\wedge \pi(g_i)) \\
%=\sum_i n_i(1\wedge \pi(g_i))=0.
%\]
\end{proof}

\begin{cor}
Let $G$ be the group defined by a finite Wirtinger presentation $\scrP=\xr$.
Then the following statements hold.
\begin{enumerate}
\item For every $r\geq 2$, we have $H_2(G(r);\Q)=0$.
\item For every prime number $p$, the group $H_2(G(p))$ is a finitely generated elementary abelian $p$-group.
\end{enumerate}
\end{cor}

\section{Proof of Theorem~\ref{thm:main}}\label{sec:proof-main-thm}
Let $\mathfrak{S}_n$ be the symmetric group on $n$ letters, and let $p\colon B_n\to\mathfrak{S}_n$ be the canonical surjection.
%As is well known \cites{MR2672155,howlett},
As is well known,
\begin{equation}\label{eq:H_2-of-B_n-S_n}
H_2(B_n)
\cong H_{2}(\mathfrak{S}_n)\cong
\begin{cases}
0 & (n\leq 3),\\
\mathbb{Z}/2 & (n\geq 4).
\end{cases}
\end{equation}
The computation of $H_2(B_n)$ can be obtained, for example, from
Clancy--Ellis~\cite{MR2672155}, using the classical $K(\pi,1)$
theorem for braid groups; see Fadell--Neuwirth~\cite{MR0141126}
and Fox--Neuwirth~\cite{MR0150755}.
The computation of $H_2(\mathfrak{S}_n)$ follows from Howlett's
formula for Coxeter groups~\cite{howlett}.
Moreover, the canonical surjection
$p\colon B_n\to\mathfrak{S}_n\cong B_n(2)$ is the case $r=2$
of the canonical projection considered in Theorem~\ref{thm:surj-Wirtinger}.
Therefore Theorem~\ref{thm:surj-Wirtinger} implies that
\[
p_*\colon H_2(B_n)\to H_2(\mathfrak{S}_n)
\]
is surjective. Together with \eqref{eq:H_2-of-B_n-S_n}, this shows that
$p_*$ is an isomorphism.
We now prove Theorem~\ref{thm:main}.
The case $n=3$ follows from Corollary~\ref{cor:vanishing}.
Assume that $n\geq 4$.
First, suppose that $r$ is even.
Then $p\colon B_{n}\to B_{n}(2)$ factors as
\[
p\colon B_{n}\xrightarrow{\pi}B_{n}(r)\xrightarrow{q} B_{n}(2)=\mathfrak{S}_n.
\]
Consider the induced homomorphisms on homology groups
\[
H_{2}(B_{n})\xrightarrow{\pi_{*}}H_{2}(B_{n}(r))\xrightarrow{q_{*}} H_{2}(B_{n}(2)).
\]
Since $\pi_{*}$ is surjective and $p_{*}=q_{*}\circ \pi_{*}$ is an isomorphism, both $\pi_{*}$ and $q_{*}$ must be isomorphisms.
Therefore, $H_{2}(B_{n}(r))\cong\Z/2$.
Next, suppose that $r$ is odd.
By Theorem~\ref{thm:surj-Wirtinger} and \eqref{eq:H_2-of-B_n-S_n}, $H_2(B_n(r))$ is isomorphic to either $\Z/2$ or $0$.
Hence, $2u=0$ for every $u\in H_{2}(B_{n}(r))$.
On the other hand, Theorem~\ref{thm:exponent} implies that $ru=0$.
Therefore, $u=0$.
Thus, $H_2(B_n(r))=0$ if $r$ is odd.

\section{Artin groups}\label{sec:Artin}
In this section, we apply Theorems~\ref{thm:surj-Wirtinger} and~\ref{thm:exponent} to Artin groups and their quotient groups.
Let $n$ be a positive integer and set $[n]\coloneqq \{1,2,\dots,n\}$.
A {Coxeter matrix} on $[n]$ is an $n\times n$ symmetric matrix
$M=(m(i,j))_{i,j\in [n]}$ satisfying the following conditions.
\begin{itemize}
\item $m(i,i)=1$ for every $i\in [n]$,
\item $m(i,j)=m(j,i)\in \{2,3,4,\dots\}\cup\{\infty\}$
for every $i\not=j\in [n]$.
\end{itemize}
The {Artin group} $A_M$ associated with a Coxeter matrix $M$ is the group with generators $a_i$ $(i\in [n])$ and defining relations
\begin{equation}\label{eq:rel-Artin0}
(a_{i}a_{j})_{m(i,j)}=(a_{j}a_{i})_{m(i,j)}
\end{equation}
for every pair of distinct elements $i,j\in [n]$ satisfying $m(i,j)<\infty$.
The corresponding Coxeter group $W_M$ is the group with generators $s_i$ $(i\in [n])$ and defining relations
\begin{equation}\label{eq:Coxeter-rel}
(s_is_j)^{m(i,j)}=1
\quad
(i,j\in [n],\ m(i,j)<\infty).
\end{equation}
The relations \eqref{eq:Coxeter-rel} are equivalent to
\[
s_i^2=1\ (i\in[n]),\quad
(s_{i}s_{j})_{m(i,j)}=(s_{j}s_{i})_{m(i,j)}
\
(i\not=j\in [n],\ m(i,j)<\infty).
\]
Therefore, there is a canonical surjection $\pi\colon A_M\to W_M$, $a_i\mapsto s_i$.
As in the case of braid groups, the presentation of an Artin group can be rewritten as a finite Wirtinger presentation with generators $a_i$ $(i\in [n])$.
Indeed, the relation $(a_ia_j)_{m(i,j)}=(a_ja_i)_{m(i,j)}$ 
in \eqref{eq:rel-Artin0} can be rewritten as the following conjugacy relation:
\[
(a_ja_i)_{m(i,j)-1}^{-1}a_i(a_ja_i)_{m(i,j)-1} = 
\begin{cases}
a_j & (m(i,j)\text{ is odd}),\\ 
a_i & (m(i,j)\text{ is even}).
\end{cases} 
\]
With respect to this finite Wirtinger presentation, the Coxeter group $W_M$ is precisely the quotient group $A_M(2)$ of $A_M$.
For each Artin group $A_M$, a finite CW complex $\operatorname{Sal}(M)$, called the Salvetti complex, was constructed in~\cites{MR1368655,MR1295551}.
This complex satisfies
\[ \pi_1(\operatorname{Sal}(M))\cong A_M.\]
It is conjectured that $\operatorname{Sal}(M)$ is an Eilenberg--MacLane space $K(A_M,1)$.
This conjecture is called the $K(\pi,1)$ conjecture for Artin groups.
The $K(\pi,1)$ conjecture is known to hold in many cases, including finite type (Deligne \cite{MR0422673}) and affine type (Paolini--Salvetti \cite{MR4243019}), but it remains open in general.
For Artin groups and the $K(\pi,1)$ conjecture, see Paris \cites{MR2497781,MR3205598,MR3207280}.
For the classes of Artin groups for which the $K(\pi,1)$ conjecture is known to hold, see Huang \cite{MR4824731}.
Clancy--Ellis \cite{MR2672155}*{Proposition~3.2} determined the second homology group of the Salvetti complex $\operatorname{Sal}(M)$ for every Artin group $A_M$.
More precisely, there are nonnegative integers $m,n\geq 0$, determined combinatorially from the Coxeter matrix $M$, such that
\[ H_2(\operatorname{Sal}(M)) \cong 
\mathbb{Z}^{\oplus m} \oplus (\mathbb{Z}/2)^{\oplus n}. \]
The author and Liu determined the second mod $2$ homology group of
every Artin group in~\cite{MR3748252}, without assuming an affirmative
solution of the $K(\pi,1)$ conjecture.
The proof of the following theorem is based on the same argument as that
used in Akita--Liu~\cite[Corollaries~3.21 and~3.22]{MR3748252}.
In those corollaries, the hypotheses are stated as combinatorial
sufficient conditions on the Coxeter graph.
By the Clancy--Ellis formula recalled above, these conditions imply that
the free part of $H_2(\operatorname{Sal}(M))$ vanishes, and hence that
$H_2(\operatorname{Sal}(M))$ is an elementary abelian $2$-group.
We state the result under this homological assumption, since this is the
only property of the Salvetti complex needed in the proof.
For completeness, we give a proof.
\begin{thm}
\label{thm:Artin-elementary-abelian}
Suppose that $H_2(\operatorname{Sal}(M))$ is an elementary abelian $2$-group, that is,
$H_2(\operatorname{Sal}(M))\cong(\mathbb{Z}/2)^{\oplus k}$
for some $k\geq 0$.
Then the classifying map
$
c\colon \operatorname{Sal}(M)\to K(A_M,1)
$
and the canonical surjection
$
\pi\colon A_M\to W_M= A_M(2)
$
induce isomorphisms
\[
c_*\colon
H_2(\operatorname{Sal}(M))
\to
H_2(A_M),
\quad
\pi_*\colon
H_2(A_M)
\to
H_2(W_M).
\]
Consequently,
\[
H_2(A_M)
\cong
H_2(W_M)
\cong
(\mathbb{Z}/2)^{\oplus k}.
\]
\end{thm}

\begin{proof}
Since the free part of $H_2(\operatorname{Sal}(M))$ vanishes, comparison of the formula for $H_2(\operatorname{Sal}(M))$ in Clancy--Ellis \cite{MR2672155}*{Proposition~3.2} with the formula for $H_2(W_M)$ in Howlett \cite{howlett}*{Theorem~A} gives
\[
H_2(W_M)
\cong
H_2\bigl(\operatorname{Sal}(M)\bigr)
\cong
(\mathbb{Z}/2)^{\oplus k}.
\]
The classifying map $c\colon \operatorname{Sal}(M)\to K(A_M,1)$ induces a surjection on the second homology groups
\[
c_*\colon
H_2(\operatorname{Sal}(M))
\twoheadrightarrow
H_2(A_M).
\]
On the other hand, by Theorem~\ref{thm:surj-Wirtinger}, the canonical surjection
$
\pi\colon A_M\to W_M
$
induces a surjection on the second homology groups
\[
\pi_*\colon
H_2(A_M)
\twoheadrightarrow
H_2(W_M).
\]
Therefore, we obtain a sequence of surjections
\[
(\mathbb{Z}/2)^{\oplus k}
\cong
H_2(\operatorname{Sal}(M))
\xrightarrow{c_*}
H_2(A_M)
\xrightarrow{\pi_*}
H_2(W_M)
\cong
(\mathbb{Z}/2)^{\oplus k}.
\]
Since the groups at both ends are finite and have the same order, both $c_*$ and $\pi_*$ are isomorphisms.
\end{proof}

We emphasize that Theorem~\ref{thm:Artin-elementary-abelian} holds without assuming an affirmative solution of the $K(\pi,1)$ conjecture.
Using Theorem~\ref{thm:Artin-elementary-abelian}, 
we can prove the following theorem by the same argument as in the proof of Theorem~\ref{thm:main}
in \S\ref{sec:proof-main-thm}.
\begin{thm}
Suppose that the second homology group of the Salvetti complex of an Artin group $A_M$ satisfies
$
H_2(\operatorname{Sal}(M))
\cong
(\mathbb{Z}/2)^{\oplus k}
$
for some $k\geq 0$.
Then, for every $r\geq 2$,
\[
H_2(A_M(r))\cong\begin{cases}
(\mathbb{Z}/2)^{\oplus k} & (r\text{ is even}), \\
0 & (r\text{ is odd}).
\end{cases}
\]
\end{thm}

\section{Word labelled oriented graphs}\label{sec:WLOG}
By Corollary~\ref{cor:vanishing}, if $G$ is the group defined by a finite Wirtinger presentation $\scrP=\xr$ and $H_2(G)=0$, then $H_2(G(r))=0$ for every $r\geq 2$.
In this section, we give one method for constructing such presentations.
For this purpose, we first explain that finite Wirtinger presentations are encoded by word labelled oriented graphs.
A {word labelled oriented graph} (WLOG) $\Gamma$ is a finite graph with a vertex set $V=V(\Gamma)$, an edge set $E=E(\Gamma)$, maps
\[
\iota,\tau\colon E\to V
\]
specifying the initial and terminal vertices of each edge, and a map
\[
\lambda\colon E\to F(V),
\]
where $F(V)$ is the free group on $V$.
The map $\lambda$ is called the {labelling function}.
The graph $\Gamma$ may have loops and multiple edges.
If $\lambda(E)\subset V$, then $\Gamma$ is called a {labelled oriented graph} (LOG).
For a WLOG $\Gamma$, the finite Wirtinger presentation
\[
\scrP_\Gamma=
\left\langle
V \mid \lambda(e)^{-1}\iota(e)\lambda(e)=\tau(e)\ (e\in E)
\right\rangle
\]
is called the Wirtinger presentation associated with $\Gamma$.
Conversely, let $\mathscr{P}=\xr$ be a finite Wirtinger presentation.
Take $X$ as the vertex set, and associate an oriented edge
\[
e\colon x\xrightarrow{\,w\,}y
\]
to each relation
$
w^{-1}xw=y.
$
Namely, define $\iota(e)=x$, $\tau(e)=y$, and $\lambda(e)=w$.
In this way, we obtain a WLOG $\Gamma_\scrP$ from $\mathscr{P}$.
We call $\Gamma_\scrP$ the WLOG associated with $\mathscr{P}$.
LOGs were introduced by Howie \cite{Howie}.
WLOGs were also essentially introduced by Howie \cite{Howie}.
Howie calls a WLOG whose underlying graph is a tree a weakly labelled oriented tree.
Howie \cite{Howie}*{p.~286} observes the following fact for LOGs.
For completeness, we give a proof.
\begin{pro}
\label{pro:homology-presentation-complex-WLOG}
Let $\mathscr{P}=\langle X\mid R\rangle$ be a finite Wirtinger presentation, 
and let $\Gamma=\Gamma_{\mathscr{P}}$ be the WLOG associated with $\mathscr{P}$.
Let $K_{\mathscr{P}}$ be the presentation complex of $\mathscr{P}$.
Set $\Gamma_+\coloneqq \Gamma\sqcup\{*\}$, and regard the added point $*$ as the basepoint.
Then
\[
H_*(K_{\mathscr{P}})
\cong
H_*(\widetilde{\Sigma}\Gamma_+).
\]
Here $\widetilde{\Sigma}\Gamma_+$ denotes the reduced suspension of $\Gamma_+$ with basepoint $*$.
\end{pro}

\begin{proof}
Write the edge corresponding to each relation
$
w^{-1}xw=y
$
as
$
e\colon x\xrightarrow{\,w\,}y.
$
Give each $2$-cell of the presentation complex $K_{\mathscr{P}}$ the orientation opposite to the orientation determined by the corresponding relator
$
w^{-1}xwy^{-1}.
$
Then the reduced cellular chain complex of $K_{\mathscr{P}}$ is given by
\[
0\to
\mathbb{Z}[E(\Gamma)]
\xrightarrow{\partial}
\mathbb{Z}[V(\Gamma)]
\to 0.
\]
Indeed, the contributions of $w^{-1}$ and $w$ cancel, and hence
\[
\partial(e)=\tau(e)-\iota(e).
\]
On the other hand, equip each edge $e\in E(\Gamma)$ with its given orientation in $\Gamma$.
Then
\[
\widetilde C_1(\Gamma_+)
=
C_1(\Gamma_+)
\cong
\mathbb{Z}[E(\Gamma)],
\]
and
\[
\widetilde C_0(\Gamma_+)
=
\bigoplus_{v\in V(\Gamma)}
\mathbb{Z}(v-*)
\cong
\mathbb{Z}[V(\Gamma)] .
\]
Under these isomorphisms, the boundary operator of $\Gamma_+$ is also given by
\[
\partial(e)=\tau(e)-\iota(e).
\]
Since the reduced suspension shifts the degree of the reduced cellular chain complex by one, we have
$
\widetilde C_*(K_{\mathscr{P}})
\cong
\widetilde C_*\bigl(\widetilde{\Sigma}\Gamma_+\bigr).
$
Therefore,
$
\widetilde H_*(K_{\mathscr{P}})
\cong
\widetilde H_*\bigl(\widetilde{\Sigma}\Gamma_+\bigr).
$
Since both spaces are connected, we obtain
\[
H_*(K_{\mathscr{P}})
\cong
H_*\bigl(\widetilde{\Sigma}\Gamma_+\bigr).
\qedhere\]
\end{proof}

\begin{pro}\label{thm:WLOG-forest}
Let $\scrP=\langle X\mid R\rangle$ be a finite Wirtinger presentation, and suppose that the associated WLOG $\Gamma=\Gamma_{\mathscr{P}}$ is a forest.
Then the group $G$ defined by $\scrP$ satisfies $H_2(G)=0$.
Consequently, $H_2(G(r))=0$ for every $r\geq 2$.
\end{pro}
\begin{proof}
%Set $\Gamma_+=\Gamma\sqcup\{*\}$.
By Proposition \ref{pro:homology-presentation-complex-WLOG} and the suspension isomorphism,
\[ H_2(K_{\mathscr{P}}) \cong H_2(\widetilde{\Sigma}\Gamma_+) \cong  H_1(\Gamma_+). \]
Since $\Gamma$ is a forest and $*$ is an isolated point, $\Gamma_+$ is also a forest.
Therefore,
\[H_2(K_{\mathscr{P}})\cong H_1(\Gamma_+)=0. \]
Since $\pi_1(K_{\mathscr{P}})\cong G$, there is a classifying map
$c\colon K_{\mathscr{P}}\to K(G,1)$,
and the induced homomorphism $c_*\colon H_2(K_{\mathscr{P}})\to H_2(G)$ is surjective.
Hence, $H_2(G)=0$.
Moreover, Corollary~\ref{cor:vanishing} implies that $H_2(G(r))=0$ for every $r\geq 2$.
\end{proof}
\begin{rem} 
In Proposition~\ref{thm:WLOG-forest}, if the WLOG $\Gamma$ is a LOG, the vanishing $H_2(G)=0$ also follows from Gilbert \cite{MR3627395}*{Theorem~2.2 (b)}.
\end{rem}

\begin{eg}
Let $K\subset S^3$ be a knot, and let
\[
G_K\coloneqq \pi_1(S^3\setminus K)
\]
be the knot group of $K$.
Let $G_K(r)$ denote the quotient group associated with a Wirtinger presentation obtained from a diagram of the knot.
Since all generators of the Wirtinger presentation are mutually conjugate meridians, if we choose one meridian $\mu\in G_K$, then
\[ 
G_K(r) \cong G_K/\langle\!\langle \mu^r\rangle\!\rangle . 
\]
Here $\langle\!\langle \mu^r\rangle\!\rangle$ is the normal closure of $\mu^r$ in $G_K$.
Therefore, $G_K(r)$ does not depend on the choice of diagram.
The group $G_K(r)$ can be regarded as the orbifold fundamental group of the orbifold whose underlying space is $S^3$, whose singular locus is $K$, and whose local group has order $r$
(cf.\ Collin--Steer \cite{MR1703606}*{p.~151}).
In particular, $G_K(2)$ is called the $\pi$-orbifold group
(Boileau--Zimmermann \cite{MR0978294}).
It is well known that
\[
H_2(G_K)=0
\]
for knot groups.
Therefore, Corollary~\ref{cor:vanishing} implies that
\[
H_2\bigl(G_K(r)\bigr)=0
\]
for every integer $r\geq 2$.
The well-known fact $H_2(G_K)=0$ can also be proved by using Proposition~\ref{thm:WLOG-forest}.
Indeed, one relation in a Wirtinger presentation obtained from a diagram of a knot is redundant.
The underlying graph of the LOG associated with the finite Wirtinger presentation obtained by deleting this relation is a path graph, and hence a tree.
Therefore, Proposition~\ref{thm:WLOG-forest} implies that $H_2(G_K)=0$.
\end{eg}

\section*{Concluding remark}
For simplicity, we have restricted ourselves to finite Wirtinger presentations in this paper, but Theorems~\ref{thm:surj-Wirtinger} and~\ref{thm:exponent} also hold for infinite Wirtinger presentations.
The proofs proceed in essentially the same way, after replacing the finite families of normal generators in Lemma~\ref{lem:Hopf-type} and Proposition~\ref{pro:surjectivity-general} with arbitrary families.

\section*{Acknowledgement}
The author was partially supported by JSPS KAKENHI
Grant Number 24K06727.

\section*{Tool Use}
OpenAI's ChatGPT was used for English-language editing,
\LaTeX\ assistance, and bibliographic checks, but not
for the derivation of mathematical results or proofs.

\end{document}